\documentclass[11pt]{amsart}
\usepackage{amssymb,latexsym,comment,url,amsmath,hyperref}

\usepackage[msc-links,initials]{amsrefs}
\usepackage{hyperref}

\usepackage[T1]{fontenc}
\usepackage{rotating,graphicx}

\usepackage{diagbox}

\usepackage{xcolor}

\usepackage{longtable,bbm}

\newcommand{\1}{\mathbbm{1}}

\newcommand{\C}{{\mathbb{C}}}

\newcommand{\disc}{\operatorname{disc}}

\newcommand{\Gal}{\operatorname{Gal}}

\newcommand{\GL}{\operatorname{GL}}

\newcommand{\Mathematica}{{\sf Mathematica}}
\newcommand{\F}{{\mathbb F}}

\newenvironment{Proof}{\par\noindent{\sc Proof:}}%
{\hspace*{\fill}\nobreak$\Box$\par\medskip}
{\hspace*{\fill}\nobreak$\Box$\par\medskip}

\newtheorem{Proposition}{Proposition}[section]
\newtheorem{Theorem}[Proposition]{Theorem}
\newtheorem{Lemma}[Proposition]{Lemma}

\theoremstyle{definition}

\newtheorem{Remark}[Proposition]{Remark}

\renewcommand{\P}{\mathbb P}
\newcommand{\h}{\overline{h}}

\begin{document}

	\title[Finite Fourier transform of doubly singular binary quintic forms]{Finite Fourier transform of doubly singular binary quintic forms}

	\author[M. Wafik]%
	{Mohamed Wafik}

	\email{mwafik@sc.edu}

	\date{}

	\begin{abstract}
    Let $f$ be a binary quintic form over a finite field $\F_p$. We compute the finite Fourier transform of the indicator function of binary quintic forms with at most three distinct roots over $\overline{\F}_p$, or equivalently, forms whose discriminant is strongly divisible by $p^2$. Using Sylvester's canonical form for binary forms of odd degree together with the classical ring of invariants of the binary quintic, we classify such forms according to their splitting type and to the vanishing of some invariants. The problem is reduced to point counting on a few varieties arising from suitable bilinear pairings. Assembling these counts yields a closed formula, stated in Theorem \ref{thm:main}, for the Fourier transform in terms of the number of distinct roots, the number of distinct repeated roots, the invariants of $f$, and the trace of Frobenius on an associated hyperelliptic curve. The approach parallels recent work of Ishitsuka, Taniguchi, Thorne, and Xiao on singular binary quartic forms, and complements independent, concurrent work of Ishitsuka treating the analogous problem for singular binary quintic forms.
	\end{abstract}
	
	\maketitle

	\section{Introduction}

Let $V$ be a vector space defined over the finite field $\F_p$. Let $\phi:V\to \C$ be a complex-valued function on the vector space $V$. One method to establish equidistribution results for $\phi$ is via its finite Fourier transform $\widehat{\phi}:\widehat V\to \C$ defined by
\[\widehat\phi (\psi):=\frac{1}{|V|}\sum_{v\in V}\phi(v)\psi(v),\]
where $\widehat V$ denotes the space of additive characters of $V$. Since the space of additive characters $\widehat V$ is isomorphic to the dual space $V^*$, which in turn is isomorphic to the space itself $V$, by abuse of notation, the Fourier transform is often associated to the space $V$ as defined by $\widehat\phi:V\to \C$
\[\widehat{\phi}(w):=\frac{1}{|V|}\sum_{v\in V}\phi(v)e^{2\pi i[v,w]/p}\]
where $[\cdot,\cdot]:V\times V\to \F_p$ denotes a bilinear form.

Exponential sums and finite Fourier transforms are classical tools for extracting arithmetic information from families of algebraic objects (see e.g.\ \cite{sums_book}). In arithmetic statistics, the Fourier transform plays a recurring role. The root-counting function on binary cubic forms, for instance, appears in Bhargava, Shankar, and Tsimerman's proof of negative secondary terms in the Davenport--Heilbronn theorem on cubic fields \cite{Bhargava}. Analogous results can use explicit formulas for the Fourier transform on the space of binary degree $n$ forms. The present paper carries out this computation for the space of binary quintic forms.

When $V=V_n$ is the space of binary degree $n$ forms, equipped with the twisted action of $\GL_2$, and $\phi$ is a $\GL_2$-invariant map on $V$, this transform has already been computed explicitly for a few degrees $n$, by methods that grow markedly more elaborate as $n$ increases. For $n\leq 3$, the orbits of the $\GL_2$ action on $V_n$ correspond to the splitting types of the forms in $V_n$. Methods developed by Taniguchi and Thorne in Proposition 5 of \cite{generalized} were used to compute a matrix linear transformation to write the Fourier transform of a $\GL_2$ map in terms of the values of the original map; the case of binary cubic forms had in fact been treated concretely, via the associated orbital Gauss sums, somewhat earlier by Mori \cite{mori}, whose formula Taniguchi and Thorne reprove within their general framework.

The space $V_4$ of binary quartic forms is of a different character: its orbits are not in correspondence with the splitting types, and in fact, the number of orbits depends on the base field $\F_p$. This already places $V_4$ outside the scope of \cite{generalized}, and new techniques were required. Kamenetsky's thesis \cite{thesis} carried out a preliminary classification of $\GL_1\times \GL_2$-orbits on $V_4$ over $\F_p$ toward this end, and Ishitsuka, Taniguchi, Thorne, and Xiao \cite{quartic} then computed the transform of the indicator function of singular quartic forms in full, by projectivizing the transform and decomposing the resulting point-counting problem into several auxiliary projective schemes indexed by splitting type. The most delicate of these schemes is a genus-one curve, whose Jacobian is an elliptic curve $E'_f$ arising from the general theory of coregular spaces and genus-one curves of Bhargava and Ho \cite{bh2}; strikingly, the point-counting function $a_p(E'_f)$ of this curve appears explicitly in their closed formula for the transform, in place of the polynomials-in-$p$ that arise in the prehomogeneous cases $n\leq 3$.

We carry out the analogous computation one degree further, for the space $V_5$ of binary quintic forms, which is not even coregular \cite{original_syl,generalized_syl}, making it the next case in this hierarchy of increasing difficulty. In place of a distinguished pair of generating invariants, binary quintic forms admit four generating invariants $J, K, L, H$, compactly described via the transvectant following Abdesselam \cite{invariants}. Because $5$ is odd, quintic forms also admit a particularly convenient normal form due to Sylvester \cite{original_syl}, later clarified in \cite{generalized_syl,sylvester}, realizing every binary quintic form as a sum of products of powers of at most three linear forms; we record this normal form as Theorem \ref{sylv_thm} below. Together, the normal form and the invariants let us separate binary quintic forms into finitely many families, according to their splitting type over $\F_p$, $\F_{p^2}$, and $\F_{p^3}$, and according to the vanishing of the invariants.

Following the geometric-decomposition strategy introduced for the quartic case in \cite{quartic}, we projectivize the Fourier transform of the indicator function $\1_3$ of doubly singular binary quintic forms, that is, forms with at most three distinct roots over $\overline{\F}_p$, or equivalently, of forms whose discriminant is strongly divisible by $p^2$ in the sense of \cite{sd}, and reduce its computation to five auxiliary point counts, indexed by the splitting types $(1^5)$, $(1^41)$, $(1^32)$, $(1^31^2)$, and $(12^2)$. Three of these counts follow directly from counting the roots of $f$ and its low-order partial derivatives; the remaining two require a case analysis governed by the roots of a quadratic, respectively cubic, form built from the higher partial derivatives of $f$, a catalecticant-type matrix in the sense of \cite{cat}, which we control using the invariants $J$, $K$, and $L$. As in the quartic case, the most delicate of these counts reduces to an auxiliary curve $H_f$, here a curve of the form $z^2 = f_{xy}^2 - f_{xx}f_{yy}$, which is (up to sign) the classical Hessian covariant of $f$; assembling the five counts, given in Propositions \ref{main_prop} and \ref{prop:1312}, yields the closed formula for $\widehat{\1}_3(f)$ recorded in our main Theorem. 
\begin{Theorem}\label{thm:main}
        Let $p>5$ be a rational prime number. Let $\omega_p(f)$ and $d_p(f)$ denote the number of distinct roots and number of distinct repeated roots of $f$ over $\F_p$. Let $a_p(f)=p+1-|H_f|$, where
        \[H_f: z^2=f_{xy}(x,y)^2-f_{xx}(x,y)f_{yy}(x,y),\]
        is a possibly singular weighted projective curve, and define $s_p(f)$ to be 
        \[s_p(f):=\sum_{[\alpha:\gamma]\in \P(\F_p), C_2(f,\alpha,\gamma)=0}\left(\dfrac{-2C_1(f,\alpha,\gamma)}{p}\right).\]
        Then 
        \[p^6\widehat\1_{3}(f)=\begin{cases}
           2p^4-p^2&f=0\\
           2p^3-2p^2&f\in(1^5)\\
           2p^3-3p^2+p&f\in(1^41)\\
           p^3-2p^2+p-(p^2-p)\left(\dfrac{6}{p}\right)&f\in(1^31^2)\\
           p^3-p^2+2p+p\left(\dfrac{6}{p}\right)&f\in(1^311)\\
           p^3-p^2+p\left(\dfrac{6}{p}\right)&f\in(1^32)\\
           -d_p(f)p^2+(\omega_p(f)-1)p&L(f)=K(f)=0\neq J(f)\\
           
           (1+s_p(f)-d_p(f))p^2+(\omega_p(f)+a_p(f)-1)p&L(f)=0\neq K(f)\\
           p^2\left[\left(\dfrac{L(f)}{p}\right)s_p(f)-d_p(f)\right]+(\omega_p(f)+a_p(f)-1)p&L(f)\neq0\\
       \end{cases}\]
    \end{Theorem}


Independently and concurrently, Ishitsuka has extended the same geometric-decomposition method directly to the non-coregular setting of binary quintic forms, computing the transform of the indicator function $\1_4$ of singular quintic forms, i.e.\ of quintic forms with at most four distinct roots \cite{quintic_singular}. We compare the two computations briefly at the end of Section 5.

The rest of the paper is organized as follows. Section 2 recalls the finite Fourier transform, the ring of invariants of the binary quintic form via the transvectant, and Sylvester's canonical form, which we use to classify binary quintic forms by splitting type over $\F_p$, $\F_{p^2}$, and $\F_{p^3}$. Section 3 projectivizes the Fourier transform and reduces the computation of $\widehat{\1}_3(f)$ to the sizes of the five auxiliary varieties $X^f_\sigma$ described above. Section 4 computes each of these five point counts. Section 5 assembles them into the closed formula of Theorem \ref{thm:main} and closes with a comparison to \cite{quintic_singular}.

\subsection*{Acknowledgments}
    I would like to thank Dr. Frank Thorne for his advising, support, and discussions. I would like to thank Dr. Yasuhiro Ishitsuka for taking the time to review this manuscript and for the helpful insights provided.
    
    I was partially supported by the National Science Foundation under grant number DMS-2503694. Claude AI was used to review and help in the writing process.

	\section{Preliminaries}
    In this section, we recall some of the main definitions and facts from the literature that are useful in our problem.
    
    \subsection{Finite Fourier transform:} We start with the general definition of the finite Fourier transform. For a function $f$ defined on the vector space $V\cong \F_p^k$ of dimension $k$, the general form for the finite Fourier transform is defined by 
\[\widehat{f}(\psi)=\frac{1}{p^k}\sum_{v\in V}f(v)\psi(v)\]
where $\psi:V\to\C$ is an additive character. The Fourier inversion formula is given by 
\[f(v)=\sum_{\psi\in \widehat{V}}\widehat{f}(\psi)\overline{\psi}(v)\]
where $\widehat{V}$ is the space of additive characters on $V$. 

We denote the space of binary degree $n$ forms by $V_n:=\{a_0x^n+a_1x^{n-1}y+\dots+a_ny^n: a_0,a_1,\dots,a_n\in\F_p\}$. For our work, we will focus on $V_5$. Using the bilinear form $[f,g]:=\sum_{i=0}^5\frac{a_ib_i}{\binom{5}{i}}\in \F_p$, where $p>5$, $f(x,y)=\sum_{i=0}^5a_ix^{5-i}y^{i}$ and $g(x,y)=\sum_{i=0}^5b_ix^{5-i}y^{i}$, we can identify the space of additive characters $\widehat{V_5}$ with $V_5$ itself by sending $g\to e^{2\pi i [\cdot,g]/p}$. This simplifies the Fourier transform for a map $\phi:V_5\to\C$ to be
\[\widehat{\phi}(g)=\frac{1}{p^6}\sum_{f\in V_5}\phi(f)e^{2\pi i [f,g]/p}.\]

\begin{Remark}
    The bilinear form $[f,g]$ is chosen so that the $\GL_2$-invariance of a map $\phi$ is carried over to its Fourier transform under the induced $\GL_2$ action. This is achieved due to the identity $[h\circ f,h^{-T}\circ g]=[f,g]$ for $h\in \GL_2$ and under the $\GL_2$ action defined as in the next section.
\end{Remark}

 \subsection{Invariants of the binary quintic form:} We consider the twisted action of $\GL_2$ on $V_5$ defined by 
\[\begin{pmatrix}
    a&b\\c&d
\end{pmatrix}\circ f(x,y):=\frac{1}{(ad-bc)^2}f(ax+cy,bx+dy).\]
The factor $\frac{1}{(ad-bc)^2}$ is considered for this action to help identify the scalar multiplication with the scalar matrix as $\lambda I\circ f=\lambda f$. Under this action, we have four invariants generating the ring of invariants of the binary quintic forms. As per Section 2.3 of \cite{invariants}, the largest has 848 terms. However, they can be compactly written using the \textbf{transvectant} defined as below.

Following the notation in Section 2.1 of \cite{invariants}, the $k^{th}$ \textbf{transvectant} of forms $F$ and $G$ of degrees $n$ and $r$ is given by
\[(F,G)_k:=\frac{(n-k)!(r-k)!}{n!r!}\sum_{i=0}^k(-1)^i\binom{k}{i}\frac{\partial^k F}{\partial x^{k-i}\partial y^i}\frac{\partial^k G}{\partial x^{i}\partial y^{k-i}}.\]
The transvectant is mainly used to generate new covariants out of old ones. Using the transvectant, we can define four covariants:
\[\begin{matrix}
    C_1(f,x,y):=(f,f)_4&&C_2(f,x,y):=(f,C_1)_2\\
    C_3(f,x,y):=(C_2,C_2)_2&&C_4(f,x,y):=(C_2,C_1)_2
\end{matrix}\]
which in turn are used to define the four generating invariants:
\[\begin{matrix}
    J(f):=-\frac{1}{2}(C_1,C_1)_2&&K(f):=\frac{1}{8}(C_1,C_3)_2\\
    L(f):=\frac{1}{96}(C_3,C_3)_2&&H(f):=-\frac{1}{384}((C_4,C_3)_1,(C_1,C_4)_1)_1
\end{matrix}\]

Note that the Hessian covariant $\operatorname{He}(f,x,y)=\left|\begin{matrix}
    f_{xx}(x,y)&f_{xy}(x,y)\\
    f_{xy}(x,y)&f_{yy}(x,y)
\end{matrix}\right|$ can also be defined using the transvectant by $\operatorname{He}(f,x,y)=200(f,f)_2$.

Denote the discriminant of a binary quintic form $f$ by $\disc(f)$. It can be confirmed using \Mathematica\ that $\disc(f)=5^5(J(f)^2-128K(f))$, as mentioned in \cite{invariants}. We are especially interested in binary quintic forms with discriminant strongly divisible by $p^2$. As defined in the introduction of \cite{sd}, the discriminant $\disc(f)$ is said to be \textbf{strongly divisible} by $p^2$ if for any binary quintic form $g$, $p^2|\disc(f+p\cdot g)$. That means $p^2$ strongly divides the discriminant of a binary form $f$ if and only if $f$ has a root with multiplicity at least 3, or has at least two distinct repeated roots.

This definition of strong divisibility is introduced in \cite{sd} in order to compute the density of polynomials with squarefree discriminant, by sieving out those whose discriminant is not squarefree. The tail estimate for such polynomials is split into two parts. Those with discriminant strongly divisible by $p^2$ are detectable mod $p$ and are treated with a geometric sieve. Those with discriminant weakly divisible by $p^2$, i.e., divisible by $p^2$ but not strongly divisible by it, are first brought to a special shape and then embedded into points of $\frac{1}{2}W$ or $\frac{1}{4}W$, where $W$ is the space of integral symmetric matrices. The number of such points of bounded height is then bounded, which in turn bounds the tail. 

\subsection{Sylvester canonical form:}

One of the tools that proved to be useful in the computations is the Sylvester canonical form for binary quintic forms. In \cite{original_syl}, J. J. Sylvester introduced a new canonical form to write binary forms of odd degrees. Later, that form was studied more and sharper conditions were put in \cite[Theorem 5.2] {generalized_syl} and \cite[Theorem 3.8]{sylvester}. A simple formulation that applies to the object at hand, namely binary quintic forms, is as follows.
\begin{Theorem}\label{sylv_thm}
    Let $K$ be a field of characteristic $p>5$, with algebraic closure $\overline{K}$. Let $f(x,y)$ be a binary quintic form $f(x,y)=\sum_{i=0}^5\binom{5}{i}a_ix^{5-i}y^{i}\in K[x,y]$. Then there is at least one non-zero solution to the matrix equation
    \[\begin{pmatrix}
        a_0&a_1&a_2&a_3\\
        a_1&a_2&a_3&a_4\\
        a_2&a_3&a_4&a_5
    \end{pmatrix}\begin{pmatrix}
        c_0\\c_1\\c_2\\c_3
    \end{pmatrix}=0.\]
    Let $g(x,y)$ be a binary cubic form defined by
    \[g(x,y)=c_3x^3-c_2x^2y+c_1xy^2-c_0y^3=\prod_{i=1}^t(\alpha_ix-\beta_iy)^{m_i},\]
    where $\alpha_i,\beta_i\in \overline{K}$. Then there exist $t$ binary forms $h_i(x,y)$ of degrees $m_i-1$, respectively, such that
    \[f(x,y)=\sum_{i=1}^t(\alpha_ix-\beta_iy)^{5-(m_i-1)}h_i(x,y)\]
\end{Theorem}

With $l_1,l_2,l_3,l_4,l_5\in \overline{K}[x,y]$ denoting binary linear forms, with $l_1,l_2$ and $l_3$ being three pairwise linearly independent forms, we find three possibilities for the canonical form of a quintic form $f(x,y)$:
\begin{enumerate}
    \item If $g(x,y)=l_1l_2l_3$ splits, then $f(x,y)=l_1^5+l_2^5+l_3^5$.
    \item If $g(x,y)=l_1l_2^2$ has one double root, then $f(x,y)=l_1^5+l_2^4l_4$.
    \item If $g(x,y)=l_1^3$ has one triple root, then $f(x,y)=l_1^3l_4l_5$.
\end{enumerate}

\begin{Proof}
    A fully detailed and more general proof can be found in \cite[Theorem 5.2]{generalized_syl}. For the sake of compactness of this paper, we provide a short and direct proof for the binary quintic forms over $\F_p$ as formulated. The matrix equation having a solution is clear as the rank is at most 3, forcing the nullity to be at least 1. The three rows of the matrix equation translate to 
    \[[f(x,y),x^2g(y,-x)]=[f(x,y),xyg(y,-x)]=[f(x,y),y^2g(y,-x)]=0.\]
    Without loss of generality, using linear transformations over $\overline{\F_p}$, we can assume $l_1,l_2,$ and $l_3$ are $x,y,$ and $x-y$ respectively. The three possibilities are then shown below.
    \begin{enumerate}
        \item $g(x,y)=xy(x-y)$ with
        \begin{eqnarray*}
        \left[\sum_{i=0}^5\binom{5}{i}a_ix^{5-i}y^{i},x^3y(x+y)\right]=0&\implies & a_1+a_2=0\\
            \left[\sum_{i=0}^5\binom{5}{i}a_ix^{5-i}y^{i},x^2y^2(x+y)\right]=0&\implies & a_2+a_3=0\\
            \left[\sum_{i=0}^5\binom{5}{i}a_ix^{5-i}y^{i},xy^3(x+y)\right]=0&\implies & a_3+a_4=0.\\
        \end{eqnarray*}
        This leaves us with $f(x,y)=(a_0+a_1)x^5+(a_5-a_1)y^5-a_1(x-y)^5$.
        \item $g(x,y)=xy^2$ with
        \begin{eqnarray*}
        \left[\sum_{i=0}^5\binom{5}{i}a_ix^{5-i}y^{i},x^4y\right]=0&\implies & a_1=0\\
            \left[\sum_{i=0}^5\binom{5}{i}a_ix^{5-i}y^{i},x^3y^2\right]=0&\implies & a_2=0\\
            \left[\sum_{i=0}^5\binom{5}{i}a_ix^{5-i}y^{i},x^2y^3\right]=0&\implies & a_3=0.\\
        \end{eqnarray*}
        This leaves us with $f(x,y)=a_0x^5+y^4(5a_4x+a_5y)$.
        \item $g(x,y)=x^3$ with
        \begin{eqnarray*}
        \left[\sum_{i=0}^5\binom{5}{i}a_ix^{5-i}y^{i},x^2y^3\right]=0&\implies & a_3=0\\
            \left[\sum_{i=0}^5\binom{5}{i}a_ix^{5-i}y^{i},xy^4\right]=0&\implies & a_4=0\\
            \left[\sum_{i=0}^5\binom{5}{i}a_ix^{5-i}y^{i},y^5\right]=0&\implies & a_5=0.\\
        \end{eqnarray*}
        This leaves us with $f(x,y)=x^3(a_0x^2+5a_1xy+10a_2y^2)$.
    \end{enumerate}
\end{Proof}

\begin{Remark}\label{classify}
    One can note that the case into which $f(x,y)$ falls is invariant under the action of $\GL_2$. So, we might use invariants and covariants of $f$ to distinguish the three cases. One can use \Mathematica\ to confirm the following identities. 
\begin{enumerate}
        \item If $f=l_1^3l_2l_3$, then there are constants $c_1,c_2\in\F_p^\times$ such that $C_2(f,x,y)^2=c_1\disc(l_1l_2)^3\disc(l_1l_3)^3l_1^6=c_2C_1(f,x,y)^3$ and $L(f)=J(f)=K(f)=0$.
        \item If $f=l_1^5+l_2^4l_3$, we have for $c_1,c_2\in\F_p^\times$, $C_2(f,x,y)=c_1\disc(l_1l_2)^2\disc(l_2l_3)l_1l_2^2$, $L(f)=0$, $J(f)=\disc(l_1l_2)^4\disc(l_1l_3)$ and $K(f)^2=c_2\disc(l_1l_2)^{15}\disc(l_2l_3)^5$.
        \item If $f=l_1^5+l_2^5+l_3^5$, we get for $c_1,c_2\in\F_p^\times$, that $C_2(f,x,y)=c_1\disc(l_1l_2l_3) l_1l_2l_3$ and $L(f)=c_2^2\disc(C_2(f,x,y))$.
    \end{enumerate}
\end{Remark}
    For every binary quintic form $f$, one can check using \Mathematica\ that the vector of coefficients of $C_2(f,y,-x)$ spans the null space of the matrix in Theorem \ref{sylv_thm} when the nullity is 1, and $C_2(f,x,y)=0$ when the nullity is at least 2. 

    One can use the computations to conclude the form of $f(x,y)$ from looking at the values of the invariants as follows:
    \begin{enumerate}
        \item If $L(f)\neq 0$, then $f=l_1^5+l_2^5+l_3^5$ where $l_1,l_2,l_3\in\overline{\F}_p[x,y]$ are pairwise linearly independent.
        \item If $L(f)=0$ but $K(f)\neq0\neq J(f)$, then $f=l_1^5+l_2^4l_3$ where $l_1,l_2,l_3\in\overline{\F}_p[x,y]$ are pairwise linearly independent.
        \item If $L(f)=J(f)=0\neq K(f)$, then $f=l_1(l_1^4+l_2^4)$ where $l_1,l_2\in\overline{\F}_p[x,y]$ are pairwise linearly independent.
        \item If $L(f)=K(f)=0\neq J(f)$, then $f=l_1^5+l_2^5$ where $l_1,l_2\in\overline{\F}_p[x,y]$ are pairwise linearly independent.
        \item If $L(f)=K(f)=J(f)=0$, then $f=l^3q$ with $q\in\F_p[x,y]$ being a binary quadratic form, possibly zero.
    \end{enumerate}

    \subsubsection{Fields of definition of $l_1^5,l_2^5$ and $l_3^5$:}
    In analyzing the cases for binary quintic forms, we can assume certain relations on the conjugacy classes of $l_1^5,l_2^5$ and $l_3^5$. In this sub-section, we explain these relations. We show that the linear summands of $f$ can be taken over $\F_p$, $\F_{p^2}$, or $\F_{p^3}$ with certain conjugacy relations between the summands, depending on the field containing them.
    
    For $f=l_1^3l_2l_3$, $l_1$ is uniquely determined up to a constant factor by the unique repeated root of $f$, and $l_2,l_3$ are unique up to reordering and constant factors, where $l_2,l_3$ are either both defined over $\F_p$ or conjugates over $\F_{p^2}$. So, without loss of generality, we can take
    \[f=l_1^3q\]
    for $l_1,q \in\F_p[x,y]$.

    For $f=l_1^5+l_2^4l_3$, if $l_2\nmid l_1l_3$, then as seen in Remark \ref{classify}, the non-vanishing covariant $C_2(f,x,y)$ has a double root shared with $l_2$ and a simple root shared with $l_1$. This shows that for some constants $c_1,c_2\in\overline{\F}_p$, we have $c_1l_1$ and $c_2l_2$ are defined over $\F_p$. Furthermore, since $[f,(c_2l_2(-y,x))^5]=[l_1^5,(c_2l_2(-y,x))^5]=(l_1(\beta,-\alpha))^5\in\F_p$, where $c_2l_2=\alpha x +\beta y$, then $l_1^5\in\F_p[x,y]$. This also shows that $l_2^4l_3=f-l_1^5\in\F_p[x,y]$. So we can assume, for $a\in\F_p$ and $l_1,l_2,l_3\in\F_p[x,y]$, that
    \[f(x,y)=al_1^5+l_2^4l_3.\]
    If $f=l_1^5+l_2^5$, then we get $C_1(f,x,y)=2\disc(l_1l_2)^2l_1l_2$. That gives us two cases: 
    \begin{enumerate}
        \item Either $l_1^5$ and $l_2^5$ are defined over $\F_p$, and so, for $a,b\in\F_p$ and $l_1,l_2\in\F_p[x,y]$, we get
    \[f(x,y)=al_1^5+bl_2^5.\]
    \item Or, $l_1^5,l_2^5$ are conjugates over $\F_{p^2}$ and so for $a\in\F_{p^2}$ and $l\in \F_{p^2}[x,y]$, and writing $x\to\tilde{x}$ for the non-trivial automorphism of $\F_{p^2}/\F_p$,
    \[f=al^5+\tilde{a}\tilde{l}^{\ 5}.\]
    \end{enumerate}

    Lastly, for $f=l_1^5+l_2^5+l_3^5$, we get, using Remark \ref{classify}, that for some $c\in \overline\F_p$, $cl_1l_2l_3$ is defined over $\F_p$. If $c_1l_1=\alpha x+\beta y\in\F_p[x,y]$ for some $c_1\in\overline{\F}_p$, then by letting $q=C_2/(\alpha x+\beta y)$ and choosing $l_4\in\F_p[x,y]$ with $l_4\nmid C_2(f,x,y)$, we get $[f,(q(-y,x))^2l_4(-y,x)]=[l_1^5,q(-y,x)^2l_4(-y,x)]=\frac{1}{c_1^5}q(-\beta,\alpha)^2l_4(-\beta,\alpha)\in\F_p$. So we have $l_1^5\in \F_p[x,y]$ and $f-l_1^5=l_2^5+l_3^5\in\F_p[x,y]$, leaving us with two cases. \begin{enumerate}
        \item Either for some $a,b,c\in\F_p$ and $l_1,l_2,l_3\in\F_p[x,y]$, we have
        \[f=al_1^5+bl_2^5+cl_3^5.\]
        \item Or for $a\in \F_p$, $b\in \F_{p^2}$, $l_1\in\F_p[x,y]$ and $l_2\in\F_{p^2}[x,y]$,
        \[f=al_1^5+bl_2^5+\tilde{b}\tilde{l_2}^5.\]
    \end{enumerate}

    Finally, if none of $l_1,l_2,l_3$ have a root over $\F_p$, then their roots are conjugates over $\F_{p^3}$ and $f=al_1^5+bl_2^5+cl_3^5$ with $l_1,l_2,l_3\in\F_{p^3}[x,y]$ and $a,b,c\in\overline{\F}_p$. Since $a=\frac{[f(-y,x),l_2^2l_3^3]}{[l_1(-y,x)^5,l_2^2l_3^3]}$, $a\in\F_{p^3}$, and similarly $b,c\in\F_{p^3}$. By taking $\sigma\in \Gal(\F_{p^3}/\F_p)$ with $\sigma(l_1)=l_2$, we find $\sigma(a)=b$ since $\sigma(f)=f$. Similarly $\sigma(b)=c$ and $\sigma(c)=a$. So, without loss of generality, we can assume, for $a\in \F_{p^3}$, $l\in\F_{p^3}[x,y]$ and $\1\neq \sigma\in \Gal(\F_{p^3}/\F_p)$, that 
    \[f=al^5+\sigma(a)\sigma(l)^5+\sigma^2(a)\sigma^2(l)^5.\]

    \section{Projectivizing the Fourier transform}
    Following in the footsteps of Section 3 of \cite{quartic}, the Fourier transform can be reduced to counting points in projective spaces. For $0\leq i\leq 5$, let $\1_{i}:V_5\to\C$ denote the indicator function of binary quintic forms with at most $i$ distinct roots over $\overline{\F}_p$ along with the zero form. One can write
    \begin{eqnarray*}
        p^6\widehat\1_i(f)&=&\sum_{h\in V_5}\1_i(h)e^{2\pi i [f,h]/p}\\
        &=&1+\sum_{0\neq h\in V_5}\1_i(h)e^{2\pi i [f,h]/p}\\
        &=&1+\sum_{\overline{h}\in \P(V_5)}\sum_{h\in \overline{h}}\1_i(h)e^{2\pi i [f,h]/p}\\
        &=&1+\sum_{\overline{h}\in X_i}\sum_{h\in \overline{h}}e^{2\pi i [f,h]/p}\\
        &=&1+\sum_{\underset{[f,h]=0\text{ for some }h\in \overline{h}}{\overline{h}\in X_i}}\sum_{h\in \overline{h}}1+\sum_{\underset{[f,h]\neq0\text{ for some }h\in \overline{h}}{\overline{h}\in X_i}}\sum_{h\in \overline{h}}e^{2\pi i [f,h]/p}\\
        &=&1+\sum_{\underset{[f,h]=0\text{ for some }h\in \overline{h}}{\overline{h}\in X_i}}(p-1)+\sum_{\underset{[f,h]\neq0\text{ for some }h\in \overline{h}}{\overline{h}\in X_i}}(-1)\\
        &=&1+p|X_i^f|-|X_i|
    \end{eqnarray*}
    where $\P(V_5)$ is the projectivization of the space of binary quintic forms, 
    \[X_i:=\{\overline{h}\in \P(V_5):h\in \overline{h}\text{ has at most $i$ distinct roots over $\overline{\F}_p$}\},\]
    and 
    \[X_i^f:=\{\overline{h}\in \P(V_5):h\in \overline{h}\text{ has at most $i$ distinct roots over $\overline{\F}_p$ and }[h,f]=0\}.\]

    For our work, we will be interested in $\1_3$, the indicator map of binary quintic forms with discriminant strongly divisible by $p^2$.

    For $X_3$, one can count explicitly the 2 cases: forms with at least 2 repeated roots, possibly coinciding, $h(x,y)=q(x,y)^2l(x,y)$ for $q$ and $l$ being a binary quadratic form and a binary linear form respectively, and forms with a repeated root of multiplicity at least three $h(x,y)=l(x,y)^3q(x,y)$. To avoid double counting between the 2 cases, we can restrict the second form ($l^2 (lq)$) to have $lq$ squarefree. This is by choosing $l$ freely and then choosing $q$ to be either reducible with 2 distinct roots different from the root of $l$, or irreducible. Then
    \[|X_3|=(p^2+p+1)(p+1)+(p+1)\cdot \left(\frac{p\cdot(p-1)}{2}+\frac{p^2-p}{2}\right)=2p^3+2p^2+p+1\]

    So, it is then enough to compute $|X_3^f|$ in order to get our results.

    \section{Breakdown into simpler varieties}

    The condition $[h,f]=0$ defines a hyperplane $H_f\subset\P(V_5)$, so $X_3^f=X_3\cap H_f$. Similar to Section 3.2 of \cite{quartic}, rather than counting on $X_3$ directly, we parametrize it according to factorization shape. For each $\sigma\in\{(1^41),(1^32),(1^31^2),(12^2)\}$ (respectively $\{(1^5)\}$) we take a product of projective spaces containing the factors $P_1,P_2$ (respectively $P$) and a map $\psi_\sigma:P_1\times P_2\to\P(V_5)$ (respectively $\psi_{(1^5)}:P\to \P(V_5)$) with image in $X_3$. Setting $X_\sigma^f:=\psi_\sigma^{-1}(H_f)$, we get that each $X_\sigma^f$ is cut out by a single equation, and then mapped by $\psi_\sigma$ into $X_3^f$. The equations and associated maps are as follows.
    \begin{align*}
        &X_{(1^5)}^f=\{l\in\P(V_1):[l^5,f]=0\}&&\psi_{(1^5)}:\P(V_1)\to \P(V_5)&&\psi_{(1^5)}(l)=l^5\\
        &X_{(1^41)}^f=\{(l_1,l_2)\in\P(V_1)\times \P(V_1):[l_1^4l_2,f]=0\}&&\psi_{(1^41)}:\P(V_1)\times\P(V_1)\to \P(V_5)&&\psi_{(1^41)}(l_1,l_2)=l_1^4l_2\\
        &X_{(1^32)}^f=\{(l,q)\in\P(V_1)\times \P(V_2):[l^3q,f]=0\}&&\psi_{(1^32)}:\P(V_1)\times\P(V_2)\to \P(V_5)&&\psi_{(1^32)}(l,q)=l^3q\\
        &X_{(1^31^2)}^f=\{(l_1,l_2)\in\P(V_1)\times \P(V_1):[l_1^3l_2^2,f]=0\}&&\psi_{(1^31^2)}:\P(V_1)\times\P(V_1)\to \P(V_5)&&\psi_{(1^31^2)}(l_1,l_2)=l_1^3l_2^2\\
        &X_{(12^2)}^f=\{(l,q)\in\P(V_1)\times \P(V_2):[lq^2,f]=0\}&&\psi_{(12^2)}:\P(V_1)\times\P(V_2)\to \P(V_5)&&\psi_{(12^2)}(l,q)=lq^2\\
    \end{align*}
Since combining the count from these maps double counts certain forms, we record the fibre sizes $|\psi_\sigma^{-1}(\h)|$ by splitting type of $\h$ in Table \ref{tab:fibres}.

\begin{table}[h]
    \centering
    \caption{Fibre sizes of $\psi_\sigma$ by splitting type}\label{tab:fibres}
    \begin{tabular}{|c|c|c|c|c|c|}
    \hline
          splitting type of $\h$  & $|\psi^{-1}_{(1^5)}(\h)|$& $|\psi^{-1}_{(1^41)}(\h)|$& $|\psi^{-1}_{(1^32)}(\h)|$  & $|\psi^{-1}_{(1^31^2)}(\h)|$  & $|\psi^{-1}_{(12^2)}(\h)|$\\
          \hline
         $1^5$ & 1&1&1&1&1\\
         \hline
         $1^41$ &0&1&1&0&1\\
         \hline
         $1^31^2$ & 0&0&1&1&1\\
         \hline
         $12^2$ & 0&0&0&0&1\\
         \hline
         $1^32$ & 0&0&1&0&0\\
         \hline
         $1^311$ & 0&0&1&0&0\\
         \hline
         $1^21^21$& 0&0&0&0&1\\
         \hline
         Singular with exactly one double root & 0&0&0&0&0\\
         \hline
         non-singular& 0&0&0&0&0\\
         \hline
    \end{tabular}
\end{table}

A suitable signed combination of the columns equals $1$ on every splitting type in $X_3$, which gives
\[|X_3^f|=|X_{(1^5)}^f|-|X_{(1^41)}^f|+|X_{(1^32)}^f|-|X_{(1^31^2)}^f|+|X_{(12^2)}^f|.\]

Similarly, one can compute $|X_i^f|$ in terms of $|X_\sigma^f|$ for $i\in\{1,2\}$ and $\sigma$ being one of the splitting types as follows:
\begin{eqnarray*}
    |X_1^f|&=&|X_{(1^5)}^f|\\
    |X_2^f|&=&-|X_{(1^5)}^f|+|X_{(1^41)}^f|+|X_{(1^31^2)}^f|
\end{eqnarray*}
    So, it remains to compute the size of each variety.

    \subsection{Counting points on the simpler varieties:} Of the five varieties that we need to inspect, three follow a simple pattern in their computation. The interested reader may want to confirm and see that the pattern follows in general for $[l^kg,f]$ for $l\in V_1, g\in V_{n-k}$ and $f\in V_n$. For simplicity, we give a direct count for each of those three varieties in question explicitly.
    \subsubsection{$X_{(1^5)}^f$:} Given $l=s_0x+s_1y$, then $[l^5,f]=f(s_0,s_1)$, concluding 
    \[|X_{(1^5)}^f|=\omega_p(f)\] 
    where $\omega_p(f)$ is the number of distinct roots of $f$ over $\F_p$.

    \subsubsection{$X_{(1^41)}^f$:} Given $l_1=s_0x+s_1y$ and $l_2=t_0x+t_1y$, then $[l_1^4l_2,f]=\frac{1}{5}\left(t_0f_x(s_0,s_1)+t_1f_y(s_0,s_1)\right)$. Considering the zeros as a linear relation on $[t_0:t_1]$, we get exactly one point, unless $f_x(s_0,s_1)=f_y(s_0,s_1)=0$. In the latter case, we get $p+1$ points for $[t_0:t_1]$. This happens if and only if $[s_0:s_1]$ is a repeated root of $f$. Denoting the number of distinct repeated roots of $f$ over $\F_p$ by $d_p(f)$,  
    \[|X_{(1^41)}^f|=d_p(f)(p+1)+(p+1-d_p(f))(1)=d_p(f)p+p+1.\]

    \subsubsection{$X_{(1^32)}^f$:} Taking $l=(s_0x+s_1y)$ and $q=t_0x^2+t_1xy+t_2y^2$, then 
    \[[l^3q,f]=\frac{1}{20}\left(t_0f_{xx}(s_0,s_1)+t_1f_{xy}(s_0,s_1)+t_2f_{yy}(s_0,s_1)\right).\]
    Using a similar trick, with $t_p(f)$ denoting the number of distinct roots of $f$ of multiplicity at least 3, we get
    \[|X_{(1^32)}^f|=t_p(f)(p^2+p+1)+(p+1-t_p(f))(p+1)=t_p(f)p^2+(p+1)^2\]

    \subsection{Count of points on $X_{(12^2)}^f$:}
    Fixing $l=(s_0x+s_1y)$ and $q=(t_0x^2+t_1xy+t_2y^2)$, we can see that $[lq^2,f]$ can be considered a ternary quadratic form in $[t_0:t_1:t_2]$. We write $[lq^2,f]=(t_0\ \ t_1\ \ t_2)M_{s_0,s_1}(t_0\ \ t_1\ \ t_2)^T$. One can check using \Mathematica\ that 
    \[M_{s_0,s_1}=\frac{1}{120}\begin{pmatrix}
        f_{xxxx}(s_0,s_1)&f_{xxxy}(s_0,s_1)&f_{xxyy}(s_0,s_1)\\
        f_{xxxy}(s_0,s_1)&f_{xxyy}(s_0,s_1)&f_{xyyy}(s_0,s_1)\\
        f_{xxyy}(s_0,s_1)&f_{xyyy}(s_0,s_1)&f_{yyyy}(s_0,s_1)
    \end{pmatrix}.\]
    According to Theorems 3.8--3.11 of \cite{studentpaper}, the number of points on the conic $[lq^2,f]=0$ depends on the rank of $M_{s_0,s_1}$. It is deterministic when the rank is 0,1, or 3 with $p^2+p+1,p+1$ and $p+1$ points, respectively. When the rank of $M_{s_0,s_1}$ is 2, we get 1 or $2p+1$ points. So, further computations are needed.

    To help determine the rank of the matrix, we note the following identities that can be checked using the transvectant formulas, or directly using \Mathematica:
    \[|M_{s_0,s_1}|=-\frac{1}{6}C_2(f,s_0,s_1),\]
    and
    \[M_{s_0,s_1}^{22}-4M_{s_0,s_1}^{13}=\frac{1}{2}C_1(f,s_0,s_1),\]
    where $|M|$ denotes the determinant of the matrix $M$, and $M^{ij}$ denotes the cofactor of the $a_{ij}$ of the matrix $M=\{a_{ij}\}$.
    
    We start with one of those cases that has rank 2 in the following lemma.
    \begin{Lemma}\label{useful_lemma}
        Let $l_1=s_0x+s_1y\in \F_p[x,y]$, $q=t_0x^2+t_1xy+t_2y^2\in\F_p[x,y]$, $l_2=b_0x+b_1y\in\overline{\F}_p[x,y]$, and $l_3=c_0x+c_1y\in\overline{\F}_p[x,y]$ with $f=l_2^5+l_3^5\in\F_p[x,y]$. Write $[l_1q^2,f]=(t_0\ \ t_1\ \ t_2)M_{s_0,s_1}(t_0\ \ t_1\ \ t_2)^T$. If $l_1(-y,x),l_2(x,y),l_3(x,y)$ are pairwise linearly independent, then $M_{s_0,s_1}$ is of rank 2.

        Moreover, if $f(x,y)=ax^5+by^5$, then $[l_1q^2,f]=0$ has $2p+1$ solutions if and only if $\frac{-as_0}{bs_1}$ is a square. 
        
        If $f=(a+b\sqrt \beta )(x+\sqrt{\beta}y)^5+(a-b\sqrt \beta )(x-\sqrt{\beta}y)^5$, for $\beta\in\F_p$ being a non-square, then $[l_1q^2,f]=0$ has $2p+1$ solutions if and only if $N(\sqrt\beta)N(a+\sqrt{\beta}b)N(s_0+\sqrt\beta s_1)$ is a square, where $N:\F_{p^2}\to\F_p$ denotes the norm map.
    \end{Lemma}

    \begin{Proof}
        For $f=l_2^5+l_3^5$, we have that $C_2(f,x,y)$ is a multiple of $\disc(l_2^2)=0$ and so $|M_{s_0,s_1}|=0$. So, the rank of $M_{s_0,s_1}$ is at most 2.
        
        We also have $M_{s_0,s_1}^{22}-4M_{s_0,s_1}^{13}=\disc(l_2l_3)^2l_2(s_0,s_1)l_3(s_0,s_1)$. Since $l_1(-y,x),l_2(x,y),l_3(x,y)$ are pairwise linearly independent, $M_{s_0,s_1}^{22}-4M_{s_0,s_1}^{13}\neq 0$ and so the rank of $M_{s_0,s_1}$ is 2.

        With $[ax^5+by^5,l_1q^2]=as_0t_0^2+bs_1t_2^2$, for each solution $[\alpha:\gamma]$ to the equation $[\alpha:\gamma]^2=[bs_1:-as_0]$, we get $[\alpha:t_1:\gamma]$ is a solution to the conic, together with the solution $[0:1:0]$.

        For $f=(a+b\sqrt \beta )(x+\sqrt{\beta}y)^5+(a-b\sqrt \beta )(x-\sqrt{\beta}y)^5$, where $\beta\in\F_p$ is non-square, we get 
\[M_{s_0,s_1}=\begin{pmatrix}
    2 a s_0 + 2 \beta b s_1& 2 \beta b s_0 + 2 \beta a s_1& 2 \beta a s_0 + 2 \beta^2 b s_1\\2 \beta b s_0 + 2 \beta a s_1& 2 \beta a s_0 + 2 \beta^2 b s_1& 2 \beta^2 b s_0 + 2 \beta^2 a s_1\\2 \beta a s_0 + 2 \beta^2 b s_1& 2 \beta^2 b s_0 + 2 \beta^2 a s_1& 2 \beta^2 a s_0 + 2 \beta^3 b s_1
\end{pmatrix}\]

If $[s_0:s_1]\neq[\beta b:-a]$, one can use the basis change matrix $A=\begin{pmatrix}
    1&0&0\\
    \frac{-\beta(bs_0+as_1)}{as_0+\beta bs_1}&1&0\\
    -\beta&0&1
\end{pmatrix}$ to get $AM_{s_0,s_1}A^T=\begin{pmatrix}
    2 (a s_0 + \beta b s_1)& 0& 0\\
    0& (
  2 \beta (-a^2 + \beta b^2) (-s_0^2 + \beta s_1^2))/(a s_0 + \beta b s_1)& 
  0\\0& 0& 0
\end{pmatrix}$.
So it suffices to analyze $2(as_0+\beta bs_1)t_0^2+2\frac{\beta(a^2-\beta b^2)(s_0^2-\beta s_1^2)}{(as_0+\beta bs_1)}t_1^2=0$.  If $-\beta(a^2-\beta b^2)(s_0^2-\beta s_1^2)$ is a square, we get $2p+1$ solutions, otherwise, we get $1$ solution.

For $[s_0:s_1]=[\beta b:-a]$, we can use $A=\begin{pmatrix}
       1&1&0\\
       \frac{\beta+1}{2(\beta-1)}&\frac{1}{2}&\frac{-1}{\beta-1}\\
       -\beta&0&1
   \end{pmatrix}$ to get $AM_{s_0,s_1}A^T$\\
   $=\begin{pmatrix}
       4 \beta (-a^2 + \beta b^2)& 0& 0\\
       0& \beta (a^2 - \beta b^2)&0\\
       0& 0& 0
   \end{pmatrix}$ which gives rise to $2p+1$ solutions ($[1:\pm 2:*]$ and $[0:0:1]$). Noting that for $[s_0:s_1]=[\beta b:-a]$, we get $N(\sqrt\beta)N(a+b\sqrt{\beta})N(s_0+s_1\sqrt\beta)=(-\beta(a^2-b^2\beta))^2$ is a square so the conclusion holds.
    \end{Proof}

    Using the tools in the categorization of the Sylvester canonical form depending on the invariants and covariants, as well as the previous Lemma, we can show the following.

    \begin{Proposition}\label{main_prop}
        Number of points on $X_{(12^2)}^f$ is given by
        \[|X_{(12^2)}^f|=\begin{cases}
            (p+1)^2+p\left[\sum_{[\alpha:\gamma]\in \P(\F_p), C_2(f,\alpha,\gamma)=0}\left(\dfrac{{-2L(f)}C_1(f,\alpha,\gamma)}{p}\right)\right] & L(f)\neq 0\\
            {(p+1)^2+p\left[1+\sum_{[\alpha:\gamma]\in \P(\F_p), C_2(f,\alpha,\gamma)=0}\left(\dfrac{-2C_1(f,\alpha,\gamma)}{p}\right)\right]}&{L(f)=0\neq K(f)}\\
            (p+1)^2& L(f)=K(f)=0\neq J(f)\\
            {(p+1)^2+p}&f\in(1^32),\ f\in(1^311),\text{ or }f\in(1^31^2)\\
            {(p+1)^2+p^2}&f\in(1^41)\text{ or }f\in(1^5)\\
            (p+1)(p^2+p+1)&f=0
        \end{cases}\]
    \end{Proposition}

    Since the count depends on the rank of $M_{s_0,s_1}$, which in turn depends on certain covariants that are closely related to the Sylvester canonical form, we can break down our cases based on how the Sylvester canonical form was broken down.
    \subsubsection{If $L(f)\neq 0$:} then $f=l_1^5+l_2^5+l_3^5$ with $C_2(f,s_0,s_1)=cl_1(s_0,s_1)l_2(s_0,s_1)l_3(s_0,s_1)$. The count then depends on how many zeros $[s_0:s_1]$ of $C_2$ lie over $\P(\F_p)$.
    \begin{enumerate}
        \item If $C_2$ is irreducible, then $C_2(f,s_0,s_1)\neq 0$ for any of the $p+1$ choices of $[s_0:s_1]$ giving rank 3 with $p+1$ choices for $[t_0:t_1:t_2]$ each time to end up with $(p+1)^2$ points.
        \item If $C_2$ has splitting type $(12)$, then for some $g\in\GL_2(\F_p)$, we can write $g\circ f=(a+b\sqrt \beta )(x+\sqrt{\beta}y)^5+(a-b\sqrt \beta )(x-\sqrt{\beta}y)^5+cy^5$. For $p$ choices of $[s_0:s_1]\neq[1:0]$ we still have rank 3 and it remains to check 
        \[[xq^2,g\circ f]=[xq^2,(a+b\sqrt \beta )(x+\sqrt{\beta}y)^5+(a-b\sqrt \beta )(x-\sqrt{\beta}y)^5].\]
        By Lemma \ref{useful_lemma}, we get a case where $M_{s_0,s_1}$ has rank 2 with count of points $(p+1)+p\left(\frac{N(\sqrt\beta)N(a+\sqrt{\beta}b)N(1+\sqrt\beta \cdot 0)}{p}\right)=(p+1)+p\left(\frac{-\beta(a^2-\beta b^2)}{p}\right)$.

        Using \Mathematica, one can check that for $[\alpha:\gamma]$ being the unique root of $C_2(f,x,y)$, we get $2C_1(f,\alpha,\gamma)=t^2(a^2-\beta b^2)$ for some $t\in \F_p^\times$. We also note that since $\Gal(C_2)\not\leq A_3$, $\disc(C_2)\not\in \F_p^2$, and since $L(f)/\disc(C_2(f,x,y))\in\F_p^2$, we can replace $\beta$ by $L(f)$ to end up with $p+1+p\left(\frac{-2L(f)C_1(f,\alpha,\gamma)}{p}\right)$. Adding the $p$ cases for rank 3, we get a total of $p(p+1)+(p+1)+p\left(\frac{-2L(f)C_1(f,\alpha,\gamma)}{p}\right)=(p+1)^2+p\left(\frac{-2L(f)C_1(f,\alpha,\gamma)}{p}\right)$ points.

        \item For $C_2$ having splitting type $(111)$, we can use $g\circ f=ax^5+by^5+c(x-y)^5$ and see that the count of points with $[s_0:s_1]=[1:1],[0:1]$ or $[1:0]$ depends on whether $\frac{-a}{b}$, $\frac{-a}{c}$ or $\frac{b}{c}$, respectively, is a square or not. If $C_2$ has roots $[\alpha_i:\gamma_i]$, we replace the dependency similarly with $-2C_1(f,\alpha_i,\gamma_i)$. Noting that $L(f)$ is a square since $C_2$ splits over $\F_p$, we end up with
        \[(p-2)(p+1)+\sum_{i=1}^3\left[(p+1)+p\left(\frac{-2L(f)C_1(f,\alpha_i,\gamma_i)}{p}\right)\right].\]
    \end{enumerate}

    The three cases for $L(f)\neq 0$ can then follow a unified formula:
    \[(p+1)^2+p\sum_{\underset{C_2(f,\alpha,\gamma)=0}{[\alpha:\gamma]\in \P(\F_p)}}\left(\frac{-2L(f)C_1(f,\alpha,\gamma)}{p}\right).\]

    \subsubsection{If $L(f)=0$ but $J(f)\neq 0\neq K(f)$:} then one can take $g\circ f=ax^5+by^4(x-y)$ for some $g\in \GL_2(\F_p)$. This corresponds to $|M_{s_0,s_1}|=\frac{-1}{25}ab^2s_0s_1^2$ which implies that for $[0:1]\neq [s_0:s_1]\neq [1:0]$, we get $p+1$ points for $[t_0:t_1:t_2]$. 

    For $[s_0:s_1]=[0:1]$, we get $[y(t_0 x^2+t_1xy+t_2y^2)^2,g\circ f]=t_2b(\frac{2}{5}t_1-t_2)$ with $2p+1$ points. For $[s_0:s_1]=[1:0]$, we have $[x(t_0 x^2+t_1xy+t_2y^2)^2,g\circ f]=at_0^2+\frac{b}{5}t_2^2$ having $(p+1)+p\left(\dfrac{-b/5a}{p}\right)$ points.

    Fitting a similar formula that can absorb the dependency on the linear transformation $g\in\GL_2(\F_p)$, we notice that $C_2(f,x,y)=c_1\disc(l_1l_2)^2\disc(l_2l_3)l_1l_2^2$ has two roots over $\F_p$, denoted by $[\alpha_1:\gamma_1]$ and $[\alpha_2:\gamma_2]$ (sent to $[0:1]$ and $[1:0]$ by the linear transformation $g$), with $C_1(f,\alpha_1,\gamma_1)=0$ and $C_1(f,\alpha_2,\gamma_2)=\frac{2}{5}c^2ab$ for some $c\in \F_p^\times$. This summarizes the count to be
    \[(p+1)^2+p\sum_{\underset{C_2(f,\alpha,\gamma)=0}{[\alpha:\gamma]\in \P(\F_p)}}\left(\frac{-2C_1(f,\alpha,\gamma)}{p}\right).\]

    \subsubsection{If $L(f)=J(f)=0$ but $K(f)\neq 0$:} then we can write $g\circ f=x(ax^4+by^4)$ with the same determinant for $M_{s_0,s_1}$. For $[s_0:s_1]=[0:1]$, it reduces to counting points on $\frac{2b}{5}t_1t_2=0$ with $2p+1$ points. For $[1:0]$, we count points on $a t_0^2+\frac{b}{5}t_2^2=0$ with $p+1+p\left(\dfrac{-b/5a}{p}\right)$. The same computations show that the same formula applies and 
    \[(p+1)^2+p\sum_{\underset{C_2(f,\alpha,\gamma)=0}{[\alpha:\gamma]\in \P(\F_p)}}\left(\frac{-2C_1(f,\alpha,\gamma)}{p}\right).\]

    \subsubsection{If $L(f)=K(f)=0$ but $J(f)\neq 0$:} then $f=l_1^5+l_2^5$ with $|M_{s_0,s_1}|=0$ and $C_1(f,x,y)=2\disc(l_1l_2)^2l_1l_2$. The computation then depends on whether $C_1$ splits over $\F_p$ or is irreducible.

    If $C_1(f,x,y)$ splits over $\F_p$, then for some $g\in \GL_2(\F_p)$, we can write $g\circ f=ax^5+by^5$. By Lemma \ref{useful_lemma}, for $[0:1]\neq [s_0:s_1]\neq[1:0]$, we have $p+1+p\left(\dfrac{(-as_0)/(bs_1)}{p}\right)$. For $[xq^2,g\circ f]=at_0^2$ and $[yq^2,g\circ f]=bt_2^2$, we get $p+1$ points. So we sum up
    \begin{eqnarray*}
        &&2(p+1)+\sum_{[1:0]\neq[s_0:s_1]\neq[0:1]}(p+1)+p\left(\dfrac{(-as_0)/(bs_1)}{p}\right)\\
        &=&(p+1)^2+p\left(\dfrac{-a/b}{p}\right)\sum_{[1:0]\neq[s_0:s_1]\neq[0:1]}\left(\dfrac{s_0/s_1}{p}\right)\\
        &=&(p+1)^2.
    \end{eqnarray*}
    Since the count is independent of the linear transformation $g$, we are done.

    For $C_1(f,x,y)$ being irreducible, we can write $g\circ f=(a+b\sqrt \beta )(x+\sqrt{\beta}y)^5+(a-b\sqrt \beta )(x-\sqrt{\beta}y)^5$, for $\beta\in\F_p$ being a non-square. By Lemma \ref{useful_lemma}, for $[s_0:s_1]$, we have $p+1+p\left(\dfrac{N(\sqrt\beta)N(a+b\sqrt{\beta}) N(s_0+s_1\sqrt{\beta})}{p}\right)$. Since 
    $\sum_{[s_0:s_1]}\left(\dfrac{N(s_0+s_1\sqrt{\beta})}{p}\right)=0$, we get the same count of $(p+1)^2$.

    \subsubsection{If $L(f)=J(f)=K(f)=0$ but $C_2(f,x,y)\neq 0$:} then for some $g\in \GL_2(\F_p)$, we get $g\circ f=x^3q$ for some binary quadratic form $q$ with $x\nmid q$. This corresponds to $|M_{s_0,s_1}|=-\frac{1}{1000}q(0,1)^3s_0^3$. We only need to consider $[y(t_0x^2+t_1xy+t_2y^2)^2,x^3(u_0x^2+u_1xy+u_2y^2)]=\frac{1}{5}t_0(u_1t_0+u_2t_1)$ which has $2p+1$ points to add up to a total of $(p+1)^2+p$ points.

    \subsubsection{If $L(f)=J(f)=K(f)=C_2(f,x,y)=0$ but $f\neq 0$:} then $g\circ f=x^4l$ for some binary linear form $l$ (possibly divisible by $x$). 

    If $g\circ f=ax^5$, then $[(s_0x+s_1y)(t_0x^2+t_1xy+t_2y^2)^2,ax^5]=as_0t_0^2$ which has $p+1$ points for $s_0\neq 0$ and $p^2+p+1$ points for $s_0=0$ to sum up to $p(p+1)+(p^2+p+1)=(p+1)^2+p^2$.

    If $g\circ f=ax^4y$, then $[(s_0x+s_1y)(t_0x^2+t_1xy+t_2y^2)^2,ax^4y]=\frac{a}{5}t_0(s_1 t_0-2s_0t_1)$ which has $2p+1$ points if $s_0\neq 0$ and $p+1$ points if $s_0=0$ summing up to $p(2p+1)+(p+1)=(p+1)^2+p^2$. 

    \subsubsection{If $f=0$:} then $[h,f]=0$ for every $h\in \psi_{12^2}(\P(V_1)\times\P(V_2))$, which gives $(p+1)(p^2+p+1)$ points, concluding the counts in Proposition \ref{main_prop}.

    \subsection{Count of points on $X_{(1^31^2)}^f$:}

    Let $l_1=(s_0x+s_1y)$ and $l_2=(t_0x+t_1y)$, then we can write $[l_1^3l_2^2,f]=(t_0\ \ t_1)M_{s_0,s_1}(t_0\ \ t_1)^T$, where 
    \[M_{s_0,s_1}=\frac{1}{20}\begin{pmatrix}
        f_{xx}(s_0,s_1)&f_{xy}(s_0,s_1)\\
        f_{xy}(s_0,s_1)&f_{yy}(s_0,s_1)
    \end{pmatrix}.\]

    For $M_{s_0,s_1}\neq0$, this is a binary quadratic form with 0,1, or 2 roots depending on whether $-|M_{s_0,s_1}|$ is a non-square, zero, or a square. If $M_{s_0,s_1}=0$, we have $p+1$ solutions for $[t_0:t_1]$. But for $M_{s_0,s_1}=0$, we must have $[s_0:s_1]$ being a triple root of $f(x,y)$. So, for $f$ with no root of multiplicity 3, we get the count directly as the count of points on the curve
    \[H_f: z^2=f_{xy}(x,y)^2-f_{xx}(x,y)f_{yy}(x,y).\] 
    Otherwise, we need to give an explicit count depending on the splitting type.

    We note that even though, in some cases, the curve can be reduced to an exact count, or a count on an elliptic curve, in general, it gives a hyperelliptic curve. Indeed, the count on $H_f$ for $f=ax^5+by^5+c(x-y)^5$ depends on $a,b$ and $c$ with the count corresponding to $f=-x^5+y^5+(x-y)^5$ over $\F_7$ being 16. This exceeds the Hasse-Weil bound for elliptic curves, and hence is not generally reducible. One can check that each case from the Sylvester canonical form will generally give rise to a hyperelliptic curve, or an elliptic curve with no further general reduction, except for the case $L(f)=K(f)=0$.

    We can break down the exact count cases for which $L(f)=K(f)=0$ as follows:

    \subsubsection{If $J(f)\neq 0$:} we can write $f=l_1^5+l_2^5$. Then $|M_{s_0,s_1}|=\disc(l_1l_2)l_1^3l_2^3$. So, the count is given by $\sum_{[s_0:s_1]}(1+\left(\dfrac{-\disc(l_1l_2)l_1^3l_2^3}{p}\right))=p+1+\left(\dfrac{-\disc(l_1l_2)}{p}\right)\sum_{[s_0:s_1]}\left(\dfrac{l_1(s_0,s_1)l_2(s_0,s_1)}{p}\right)$. Taking the last sum over a linear transformation $g\circ f=ax^5+by^5$ or $g\circ f=(a+b\sqrt \beta )(x+\sqrt{\beta}y)^5+(a-b\sqrt \beta )(x-\sqrt{\beta}y)^5$ shows that the sum is zero, and hence the count is $p+1$.

    \subsubsection{$f\in (1^32)$:} $g\circ f=ax^3(x^2-\beta y^2)$ for some $\beta\in\F_p\setminus\F_p^2$. For $[s_0:s_1]=[0:1]$, $M_{s_0,s_1}=0$ with $p+1$ points. Otherwise, we check $-|M_{s_0,s_1}|=a^2s_0^4(10\beta s_0^2+6\beta^2s_1^2)/100$. For the genus zero curve $z^2=10\beta s_0^2+6\beta ^2s_1^2$, we have $p+1$ points, with $[s_0:s_1]=[0:1]$ contributing two of those points if and only if $\left(\dfrac{6}{p}\right)=1$. So, the count becomes $(p+1)+(p+1-(1+\left(\dfrac{6}{p}\right)))=2p+1-\left(\dfrac{6}{p}\right)$.

    \subsubsection{$f\in (1^311)$:} $g\circ f=ax^3y(x-y)$. Again $[s_0:s_1]=[0:1]$ contributes $p+1$ points, and $-|M_{s_0,s_1}|=a^2s_0^4(10s_0^2+6s_1^2)/400$ yields $p+1$ points, with two removed if and only if $\left(\dfrac{6}{p}\right)=1$ so we get the same count of $2p+1-\left(\dfrac{6}{p}\right)$.

    \subsubsection{$f\in (1^31^2)$:} $g\circ f=ax^3y^2$ gets the same $p+1$ points from $[0:1]$ and $-|M_{s_0,s_1}|=6\cdot a^2s_0^4s_1^2/100$ shows that $[1:0]$ contributes one point. The remaining values would each contribute no points or two points depending on whether $6\in\F_p^2$ or not. This gives the count to be 
    \[(p+1)+(1)+(p-1)(1+\left(\dfrac{6}{p}\right))=2p+1+(p-1)\left(\dfrac{6}{p}\right).\]

    \subsubsection{$f\in (1^41)$:} $g\circ f=ax^4y$ gives $-|M_{s_0,s_1}|=a^2s_0^6/25$ which contributes two points for $s_0\neq 0$ to give $(p+1)+p(2)=3p+1$.
    
    \subsubsection{$f\in (1^5)$:} $g\circ f=ax^5$ gives $-|M_{s_0,s_1}|=0$ which contributes one point for $s_0\neq 0$ to give $(p+1)+p(1)=2p+1$.

    The count summarizes with the following proposition.
    \begin{Proposition}\label{prop:1312}
        With $a_p(f)=p+1-|H_f|$ for $H_f: z^2=f_{xy}(x,y)^2-f_{xx}(x,y)f_{yy}(x,y)$, a possibly singular weighted projective curve, the number of points on $X_{(1^31^2)}^f$ is given by
        \[|X_{(1^31^2)}^f|=\begin{cases}
            p+1-a_p(f)&L(f)\neq0\text{ or }K(f)\neq0\\
            p+1&L(f)=K(f)=0\neq J(f)\\
            2p+1-\left(\dfrac{6}{p}\right)&f\in (1^32)\text{ or }f\in(1^311)\\
            2p+1+(p-1)\left(\dfrac{6}{p}\right)&f\in (1^31^2)\\
            3p+1&f\in(1^41)\\
            2p+1&f\in (1^5)\\
            (p+1)^2&f=0
        \end{cases}.\]
    \end{Proposition}

    \section{Summing up}
    We can now use the breakdown to compute $|X_3^f|$, and in turn, compute $\widehat\1_3(f)$, depending on the invariants of $f$ and the splitting type. This finishes the proof of Theorem \ref{thm:main} as follows.

    \begin{Proof}
        Using the identities $|X_3^f|=|X_{(1^5)}^f|-|X_{(1^41)}^f|+|X_{(1^32)}^f|-|X_{(1^31^2)}^f|+|X_{(12^2)}^f|$ and $p^6\widehat\1_3(f)=1+p|X_3^f|-|X_3|=p|X_3^f|-2p^3-2p^2-p$, we can go through the cases. The computations for $|X_3^f|$ are displayed for the convenience of the interested reader:
        \begin{enumerate}
            \item $f=0$:
            \[|X_3^f|=(p+1)-(p+1)^2+(p+1)(p^2+p+1)-(p+1)^2+(p+1)(p^2+p+1)=2p^3+2p^2+p+1\]
            
            \item $f\in (1^5)$:
            \[|X_3^f|=1-(2p+1)+(2p^2+2p+1)-(2p+1)+(2p^2+2p+1)=4p^2+1.\]
            
            \item $f\in (1^41)$:
            \[|X_3^f|=2-(2p+1)+(2p^2+2p+1)-(3p+1)+(2p^2+2p+1)=4p^2-p+2.\]

            \item $f\in (1^31^2)$:
            \[|X_3^f|=2-(3p+1)+(2p^2+2p+1)-(2p+1+(p-1)\left(\dfrac6 p\right))+(p^2+3p+1)=3p^2+2-(p-1)\left(\dfrac{6}{p}\right).\]

            \item $f\in (1^311)$:
            \[|X_3^f|=3-(2p+1)+(2p^2+2p+1)-(2p+1-\left(\dfrac6 p\right))+(p^2+3p+1)=3p^2+p+3+\left(\dfrac{6}{p}\right).\]

            \item $f\in (1^32)$:
            \[|X_3^f|=1-(2p+1)+(2p^2+2p+1)-(2p+1-\left(\dfrac6 p\right))+(p^2+3p+1)=3p^2+p+1+\left(\dfrac{6}{p}\right).\]

            \item $L(f)=K(f)=0\neq J(f)$:
            \[|X_3^f|=\omega_p(f)-(p+1+d_p(f)p)+(p^2+2p+1)-(p+1)+(p^2+2p+1)=2p^2+2p+\omega_p(f)-d_p(f)p.\]

            \item $L(f)=0\neq K(f)$:
            \begin{eqnarray*}
            |X_3^f|&=&\omega_p(f)-(p+1+d_p(f)p)+(p^2+2p+1)-(p+1-a_p(f))+(p^2+2p+1+p(1+s_p(f)))\\
            &=&2p^2+3p+\omega_p(f)+a_p(f)+(s_p(f)-d_p(f))p.
            \end{eqnarray*}

            \item $L(f)\neq0$:
            \begin{eqnarray*}
            |X_3^f|&=&\omega_p(f)-(p+1+d_p(f)p)+(p^2+2p+1)-(p+1-a_p(f))+(p^2+2p+1+ps_p(f)\left(\dfrac{L(f)}{p}\right))\\
            &=&2p^2+2p+\omega_p(f)+a_p(f)+\left[\left(\dfrac{L(f)}{p}\right)s_p(f)-d_p(f)\right]p.
            \end{eqnarray*}
            
        \end{enumerate}
    \end{Proof}

    The computations are simple and follow through for similar Fourier transforms for $\widehat\1_i(f)$ where $0\leq i\leq 3$. For $i=5$, the constant map $\1_5(f)=1$ has an easy-to-compute Fourier transform. For $i=4$, it corresponds to the computation of the Fourier transform of the indicator map of singular binary quintic forms. This was recently done independently by Ishitsuka in \cite{quintic_singular}. The calculations include a similar breakdown of the cases. The computations differ as they include a count on a variety with three sets of variables (namely $X_{(1^21^21)}$). However, elegant cancellations in the formula for $|X_4^f|$ reduce the computations to depend on a single summation formula instead of explicit computations and cancellations in the count of points on the varieties.

\bibliography{mybib}
\end{document}